\documentclass[11pt,a4paper]{amsart}
\usepackage[utf8]{inputenc}
\usepackage[T1]{fontenc}
\usepackage{lmodern}
\usepackage[margin=2.5cm]{geometry}
\usepackage{amsmath,amssymb,amsthm}
\usepackage[hidelinks]{hyperref}

\newtheorem{theorem}{Theorem}[section]
\newtheorem{proposition}[theorem]{Proposition}
\newtheorem{lemma}[theorem]{Lemma}

\theoremstyle{remark}
\newtheorem{remark}[theorem]{Remark}
\makeatletter
\@namedef{subjclassname@2020}{\textup{2020} Mathematics Subject Classification}
\makeatother
\newcommand{\N}{\mathbb{N}}
\newcommand{\Z}{\mathbb{Z}}
\newcommand{\R}{\mathbb{R}}
\newcommand{\E}{\mathbb{E}}
\renewcommand{\P}{\mathbb{P}}
\newcommand{\norm}[1]{\lVert #1\rVert}

\title[Mean ergodic kernel semigroups need not converge]{Mean ergodic semigroups of positive kernel operators need not converge}
\author{Zoran Misajleski}
\address{Faculty of Civil Engineering, Ss.~Cyril and Methodius University in Skopje, Skopje, North Macedonia}
\email{zokimisajleski@gmail.com}

\author{Riste \v{S}krekovski}
\address{Faculty of Mathematics and Physics, University of Ljubljana, Jadranska 21, 1000 Ljubljana, Slovenia; and Faculty of Information Studies, University of Novo Mesto, Ljubljanska 31a, 8000 Novo Mesto, Slovenia}
\email{riste.skrekovski@fmf.uni-lj.si}

\author{Daniel Velinov}
\address{Faculty of Civil Engineering, Ss.~Cyril and Methodius University in Skopje, Skopje, North Macedonia}
\email{velinov.daniel@gmail.com}

\date{DRAFT, \today}
\subjclass[2020]{47D06, 47B65, 47A35, 60J27}
\keywords{positive semigroup, kernel operator, mean ergodic, Tauberian theorem, strong convergence, Yule process}

\begin{document}
\begin{abstract}
Problem~12 in the recent collection of open problems on one-parameter operator semigroups
(arXiv:2410.00416), communicated by M.~Gerlach, asks whether every mean ergodic $C_0$-semigroup of positive
kernel operators on $L^p(\Omega,\mu)$, $1\le p\le\infty$, converges strongly as $t\to\infty$. For $p=1$ and
bounded semigroups the answer is known to be positive. We show that the answer is negative for every
$1<p<\infty$, even for contractive semigroups: binomial thinning on $L^p(\N,\mu)$ with $\mu(\{j\})=1/j$, which
describes the action of the Yule process on densities, is mean ergodic with fixed space $\{0\}$, but it is not
strongly convergent. For $p=1$ we show that the boundedness assumption in the known positive result cannot be
dropped. For $p=\infty$ the answer is positive, even without boundedness, and the convergence then takes place
in operator norm and at an exponential rate.
\end{abstract}
\maketitle

\section{Introduction}

Tauberian theorems for positive operator semigroups give conditions under which a semigroup converges as
$t\to\infty$. A prominent example is the theorem of Gerlach and Gl\"uck \cite[Theorem~3.5]{GG}: a bounded and
positive $C_0$-semigroup on a Banach lattice which contains an AM-compact operator (for instance, a kernel
operator on $L^p$, $1\le p<\infty$) and which possesses a quasi-interior fixed point is strongly convergent.
The fixed point cannot simply be omitted; the Gaussian semigroup on $L^1(\R)$ is a counterexample
\cite[Remark~3.6]{GG}. On $L^1$, however, the fixed point can be replaced by mean ergodicity: a positive,
bounded and mean ergodic $C_0$-semigroup on $L^1$ which contains a kernel operator is strongly convergent
\cite[Theorem~2.1]{GGK}; see also \cite[Problem~12, Theorem~1]{OPSO}. This led to the following question,
which is listed as Problem~12 in \cite{OPSO}.

\begin{quote}
\emph{Let $E=L^p(\Omega,\mu)$, where $1\le p\le\infty$ and $(\Omega,\mu)$ is a $\sigma$-finite measure space,
and let $(T_t)_{t\in[0,\infty)}$ be a mean ergodic $C_0$-semigroup on $E$ such that $T_t$ is a positive kernel
operator for each $t>0$. Is $(T_t)$ strongly convergent?}
\end{quote}

The comments in \cite{OPSO} conjecture a positive answer for every $p$, and more generally on every Banach
lattice, and they point out in support of this conjecture that the Gaussian semigroup on $L^p(\R)$,
$1<p<\infty$, is mean ergodic and converges strongly to $0$. Since every bounded $C_0$-semigroup on a reflexive
Banach space is mean ergodic, for $1<p<\infty$ the bounded version of the conjecture asks whether every bounded
and positive $C_0$-semigroup of kernel operators converges strongly. In discrete time this is not the case:
Gerlach and Gl\"uck gave a positive and power-bounded operator on a weighted $\ell^p$-space, $1<p<\infty$, whose
powers do not converge strongly \cite[Example~6.5]{GGlb}.

Our main result shows that the conjecture, even in its bounded version, fails in continuous time, too.

\begin{theorem}\label{thm:intro}
Let $1<p<\infty$ and let $\mu$ be the measure on $\N$ given by $\mu(\{j\})=1/j$. Then there exists a
$C_0$-semigroup $(T_t)_{t\in[0,\infty)}$ of positive and contractive kernel operators on $L^p(\N,\mu)$ which is
mean ergodic with fixed space $\{0\}$ (so $P=0$), but which is not strongly convergent.
\end{theorem}

Theorem~\ref{thm:intro} follows from Theorem~\ref{thm:A} below. The semigroup is binomial thinning,
$(T_tf)(j)=\E f(X)$ with $X\sim\mathrm{Bin}(j,e^{-t})$ and $f(0):=0$; it describes the action of the Yule
process on densities. Non-atomic examples are obtained by a tensor product construction
(Remark~\ref{rem:nonatomic}).

For $p=1$ and $p=\infty$ the answer is different. For $p=1$, Problem~12 does not assume boundedness, and we
show that this matters: there is a positive, norm-continuous and mean ergodic, but unbounded semigroup on a
weighted $\ell^1(\Z)$ (Theorem~\ref{thm:B}). For $p=\infty$ every positive, bounded and mean ergodic
$C_0$-semigroup converges strongly (Proposition~\ref{prop:C}); by means of Lotz' uniform ergodic theorem we
show that the same holds without boundedness, and that the convergence even takes place in operator norm and
at an exponential rate (Theorem~\ref{prop:Cprime}). The following table summarises the answers to Problem~12.
\begin{center}
\begin{tabular}{l|l|l}
 & bounded semigroups & no boundedness assumed\\\hline
$p=1$ & yes \cite{GGK} & no (Theorem \ref{thm:B})\\
$1<p<\infty$ & no, even contractive (Theorem \ref{thm:A}) & no\\
$p=\infty$ & yes (Proposition \ref{prop:C}) & yes (Theorem \ref{prop:Cprime})
\end{tabular}
\end{center}

\section{Preliminaries and notation}\label{sec:prelim}

Throughout, all Banach lattices and function spaces are real, and $(\Omega,\mu)$ denotes a $\sigma$-finite
measure space. For a Banach space $E$ we denote by $\mathcal L(E)$ the space of bounded linear operators on $E$.
A $C_0$-semigroup $(T_t)_{t\in[0,\infty)}$ on a Banach lattice $E$ is called positive if $T_tf\ge0$ for
all $0\le f\in E$ and all $t\in[0,\infty)$, and bounded if $\sup_{t\in[0,\infty)}\norm{T_t}<\infty$. We
call $(T_t)$ strongly convergent if the limit $\lim_{t\to\infty}T_tf$ exists for every $f\in E$; all
convergence of semigroups in this article is meant as $t\to\infty$. As in \cite[Problem~12]{OPSO}, a positive
operator $T$ on $L^p(\Omega,\mu)$ is called a (positive) kernel operator if there is a measurable
function $k\colon\Omega\times\Omega\to[0,\infty)$ such that $(Tf)(y)=\int_\Omega k(y,x)f(x)\,d\mu(x)$ for
every $f$ and almost every $y\in\Omega$; for $1\le p<\infty$ this agrees with the abstract notion of a positive
kernel operator on a Banach lattice, see \cite[Proposition~A.3]{GG}.

On a countable set $\Omega$ with a measure $\mu$, $\mu(\{j\})\in(0,\infty)$, every positive operator $T$ on
$L^p(\Omega,\mu)$, $1\le p<\infty$, is a kernel operator: $(Tf)(j)=\sum_i k(j,i)f(i)\mu(\{i\})$ with
$k(j,i)=(T\mathbf 1_{\{i\}})(j)/\mu(\{i\})\ge 0$.

\subsection*{Mean ergodicity}
Let $(T_t)_{t\in[0,\infty)}$ be a $C_0$-semigroup on a Banach space $E$. For $\tau>0$ we call
$C_\tau f:=\frac1\tau\int_0^\tau T_tf\,dt$ ($f\in E$) the Ces\`aro means of $(T_t)$. The semigroup is
called mean ergodic if $C_\tau f$ converges as $\tau\to\infty$ for every $f\in E$; in this case the
limit $Pf$ defines the mean ergodic projection $P$. We recall a few elementary facts. Since $C_\tau f$ converges, $\sup_{\tau\ge1}\norm{C_\tau}<\infty$ by the uniform boundedness principle, so
$P$ is bounded; moreover $T_sP=PT_s=P$ for $s\ge0$ (because $T_sC_\tau f-C_\tau f=\frac1\tau\int_\tau^{\tau+s}T_rf\,dr-\frac1\tau\int_0^sT_rf\,dr$
and $\frac1\tau\int_\tau^{\tau+s}T_rf\,dr=\frac{\tau+s}{\tau}C_{\tau+s}f-C_\tau f\to0$), $P$ is a projection onto the fixed space, and
$P$ vanishes on $\operatorname{ran}(T_s-I)$ and hence on $\operatorname{ran}A$ for the generator $A$: for $f\in D(A)$,
$PAf=\lim_{h\downarrow0}P(T_hf-f)/h=0$. A strongly convergent $C_0$-semigroup is bounded, by the uniform
boundedness principle and local boundedness.

\section{A counterexample for \texorpdfstring{$1<p<\infty$}{1<p<infinity}}\label{sec:p}

Throughout the section, let $\mu$ be the measure on $\N=\{1,2,\dots\}$ with $\mu(\{j\})=\frac1j$ and $E_p:=L^p(\N,\mu)$. Note that
$f\mapsto(j^{-1/p}f(j))_j$ is an isometric lattice isomorphism of $E_p$ onto $\ell^p$, so the example can equally be
realised on $\ell^p$ with counting measure. For $s\in(0,1]$ and
$f:\N\to\R$ put
\[
 (B_sf)(j):=\sum_{i=1}^{j}\binom ji s^i(1-s)^{j-i}f(i)\qquad(j\in\N),
\]
i.e.\ $(B_sf)(j)=\E f(X)$ with $X\sim\mathrm{Bin}(j,s)$ and the convention $f(0)=0$. Let $T_t:=B_{e^{-t}}$, $t\ge0$.

\begin{theorem}\label{thm:A}
Let $1\le p<\infty$ and let $(T_t)_{t\in[0,\infty)}$ be defined as above. Then the
following assertions hold.
\begin{enumerate}
\item[(a)] $(T_t)_{t\in[0,\infty)}$ is a $C_0$-semigroup of positive contractions on $E_p$; each $T_t$ is a kernel operator.
\item[(b)] $T_tf\to0$ pointwise on $\N$ for every $f\in E_p$; in particular the fixed space is $\{0\}$.
\item[(c)] $\norm{T_t\delta_1}_p\ge 2^{-1/p}e^{-4}$ for all $t\ge\log 2$, where $\delta_1=\mathbf 1_{\{1\}}$, $\norm{\delta_1}_p=1$.
(In fact $\norm{T_t\delta_1}_p\to\Gamma(p)^{1/p}/p$.)
\item[(d)] If $1<p<\infty$, then $(T_t)$ is mean ergodic with mean ergodic projection $P=0$, $T_t\to0$ in the weak
operator topology, but $(T_t)$ is not strongly convergent.
\end{enumerate}
In particular, the answer to Problem~12 of \cite{OPSO} is negative for every $1<p<\infty$.
\end{theorem}

\begin{proof}
(a) \emph{Semigroup law.} Using $\binom ji\binom il=\binom jl\binom{j-l}{i-l}$, for $1\le l\le j$,
\begin{align*}
\sum_{i=l}^{j}\binom ji s^i(1-s)^{j-i}\binom il r^l(1-r)^{i-l}
&=\binom jl (sr)^l\sum_{m=0}^{j-l}\binom{j-l}{m}\bigl(s(1-r)\bigr)^m(1-s)^{j-l-m}\\
&=\binom jl (sr)^l(1-sr)^{j-l},
\end{align*}
so $B_sB_r=B_{sr}$ and $T_{t+u}=T_tT_u$, $T_0=I$.

\emph{Contractivity.} Fix $s$ and write $b_{ji}=\binom ji s^i(1-s)^{j-i}\ge0$; then $\sum_{i=1}^jb_{ji}\le1$.
For $i\ge1$, by $\frac1j\binom ji=\frac1i\binom{j-1}{i-1}$ and the negative binomial series,
\[
\sum_{j\ge i}\frac1j\,b_{ji}=\frac{s^i}{i}\sum_{j\ge i}\binom{j-1}{i-1}(1-s)^{j-i}=\frac{s^i}{i}\,s^{-i}=\frac1i .
\tag{1}
\]
By Jensen's (or H\"older's) inequality, $|(B_sf)(j)|^p\le\bigl(\sum_ib_{ji}\bigr)^{p-1}\sum_ib_{ji}|f(i)|^p\le\sum_ib_{ji}|f(i)|^p$, hence by (1)
\[
\norm{B_sf}_p^p\le\sum_{i\ge1}|f(i)|^p\sum_{j\ge i}\frac1jb_{ji}=\sum_{i\ge 1}\frac{|f(i)|^p}{i}=\norm f_p^p .
\]
\emph{Strong continuity.} As $s\uparrow1$, $(B_s\delta_i)(j)=\binom jis^i(1-s)^{j-i}\to\delta_i(j)$ for all $j$, and by (1)
$\norm{B_s\delta_i}_1=\frac1i=\norm{\delta_i}_1$; by Scheff\'e's lemma $\norm{B_s\delta_i-\delta_i}_1\to0$. Since
$|B_s\delta_i-\delta_i|\le1$, $\norm{B_s\delta_i-\delta_i}_p^p\le\norm{B_s\delta_i-\delta_i}_1\to0$. The span of the $\delta_i$
is dense in $E_p$ and $\norm{T_t}\le1$, so $T_tf\to f$ as $t\downarrow0$ for all $f$.
Positivity is clear, and $T_t$ is a kernel operator with kernel $k_t(j,i)=i\binom ji (e^{-t})^{i}(1-e^{-t})^{j-i}$ for $1\le i\le j$ and $k_t(j,i)=0$ for $i>j$ ($t>0$)
with respect to $\mu$ (see Section~\ref{sec:prelim}).

(b) For fixed $j$, $|(B_sf)(j)|\le s\,2^j\max_{i\le j}|f(i)|\to0$ as $s\to0$. If $T_tf=f$ for all $t$ then $f=0$.

(c) $(B_s\delta_1)(j)=js(1-s)^{j-1}$, so $\norm{B_s\delta_1}_p^p=s^p\sum_{j\ge1}j^{p-1}(1-s)^{p(j-1)}$.
Let $0<s\le\frac12$. Then $1-s\ge e^{-2s}$, and for $j\in[\frac1s,\frac2s]$ we have $j^{p-1}\ge s^{1-p}$ and
$(1-s)^{p(j-1)}\ge e^{-2psj}\ge e^{-4p}$. The interval $[\frac1s,\frac2s]$ contains at least $\lfloor\frac1s\rfloor\ge\frac1{2s}$ integers.
Hence $\norm{B_s\delta_1}_p^p\ge s^p\cdot s^{1-p}\cdot e^{-4p}\cdot\frac1{2s}=\frac12e^{-4p}$.
For the limit, write the sum as $\int_0^\infty g_s(x)\,dx$ with
$g_s(x)=s^{p-1}\lceil x/s\rceil^{p-1}(1-s)^{p(\lceil x/s\rceil-1)}$. Then $g_s(x)\to x^{p-1}e^{-px}$ for $x>0$, and for
$s\le\frac12$ we have $0\le g_s(x)\le e^p(x+1)^{p-1}e^{-px}$; dominated convergence gives
$\norm{B_s\delta_1}_p^p\to\int_0^\infty x^{p-1}e^{-px}dx=\Gamma(p)p^{-p}$. For $p=2$ one has exactly
$\norm{T_t\delta_1}_2=1/(2-e^{-t})$.

(d) $E_p$ is reflexive and $(T_t)$ is bounded, so $(T_t)$ is mean ergodic \cite[Section~V.4]{EN}; $P$ is the projection onto the
fixed space, so $P=0$ by (b). Bounded nets in $E_p$ converging pointwise converge weakly, so $T_tf\to0$ weakly.
If $T_t\delta_1$ converged in norm, its limit would be the pointwise limit $0$, contradicting (c).
\end{proof}

\begin{remark}
$T_t$ is the action on $\mu$-densities of the Yule (pure birth) process $j\to j+1$ at rate $j$: identity (1) gives contractivity in $L^1(\mu)$, and $\sum_ib_{ji}\le1$ gives contractivity in $L^\infty$. Started at $1$, the arrival time at site $j$ is $H_j=\sum_{k=1}^{j-1}\xi_k/k$ with independent standard
exponential $\xi_k$, so $\E H_j=\sum_{k<j}1/k=\log j+O(1)$ and $\operatorname{Var}H_j=\sum_{k<j}1/k^2$ is
bounded; in the variable $x=\log j$ the semigroup is a discretisation
of the translation semigroup on $L^p(\R)$: in the variable $y=\log j-t$ the function $T_t\delta_1$ approaches a travelling
profile, whose $L^p$-norm is the limit $\Gamma(p)^{1/p}/p$ in Theorem~\ref{thm:A}(c). For the Poisson semigroup
$e^{t(S-I)}$ on $\ell^p(\Z)$, $1<p<\infty$ (constant rates), the variance of arrival times is unbounded, mass spreads, and $T_t\to0$ strongly;
this is the mechanism also behind the Gaussian semigroup quoted in \cite{OPSO} in support of the conjecture.
On $E_1$ the same semigroup is isometric on the positive cone and not mean ergodic (consistent with \cite{GGK}).
This can be seen explicitly: $(C_\tau\delta_1)(j)=\frac1\tau\int_0^\tau je^{-t}(1-e^{-t})^{j-1}dt=(1-e^{-\tau})^j/\tau$, hence
\[
\norm{C_\tau\delta_1}_p^p=-\tau^{-p}\log\bigl(1-(1-e^{-\tau})^p\bigr),
\]
which equals $1$ for $p=1$ and tends to $0$ like $\tau^{1-p}$ for $p>1$.
\end{remark}

\begin{remark}[Non-atomic version]\label{rem:nonatomic}
Let $1<p<\infty$ and let $(G_t)$ be the Neumann heat semigroup on $L^p(0,1)$ (positive contractive kernel operators, $G_t\mathbf 1=\mathbf 1$).
Then $T_t\otimes G_t$ is a positive contraction $C_0$-semigroup of kernel operators ($t>0$) on $L^p(\N\times(0,1),\mu\otimes dx)$,
bounded hence mean ergodic for $1<p<\infty$, and $(T_t\otimes G_t)(\delta_1\otimes\mathbf 1)=T_t\delta_1\otimes\mathbf 1$ does not converge.
Indeed, the product operators have kernel $k_t(j,i)g_t(x,y)$; contractivity follows by applying the contractive
operators $T_t$ and $G_t$ in each variable separately (Fubini), strong continuity holds on the dense span of elementary tensors,
and $\norm{T_t\delta_1\otimes\mathbf 1}_p=\norm{T_t\delta_1}_p$ is bounded below by Theorem~\ref{thm:A}(c), while the
pointwise limit is $0$.
\end{remark}

\section{The case \texorpdfstring{$p=1$}{p=1}: boundedness cannot be dropped}\label{sec:p1}
By \cite{GGK} (see also \cite[Problem~12, Theorem~1]{OPSO}) a positive, \emph{bounded} and mean ergodic
$C_0$-semigroup on $L^1$ which contains a kernel operator is strongly convergent. Problem~12 does not assume
boundedness, and in this section we show by an example that this assumption cannot be dropped. In discrete
time, positive mean ergodic operators on $L^1$ which are not power-bounded are known: Kornfeld and Kosek
showed that for every $\gamma>0$ there is a positive and mean ergodic operator $T$ on $L^1$ such that
$\norm{T^n}/n^{1-\gamma}\to\infty$ \cite{KK}. To the best of our knowledge, no continuous-time example has
been given in the literature so far.

Throughout the section, let $\varphi_a(j):=(1+|j-a|)^{-1/2}$ for $a,j\in\Z$, and
\[
 w(j):=\sum_{n=1}^\infty2^{-n}\varphi_{a_n}(j),\qquad a_n:=16^n,\qquad E:=\ell^1(\Z,w),\ \ \norm f=\sum_j|f(j)|w(j).
\]
Let $S$ be the right shift, $S\delta_j=\delta_{j+1}$, and $T_t:=e^{t(S-I)}=\sum_{k\ge0}e^{-t}\frac{t^k}{k!}S^k$.

\begin{lemma}\label{lem:A1}
Let $a,j\in\Z$ and let $m\ge0$ be an integer. Set $A_m^{a}(j):=\frac1{m+1}\sum_{k=0}^m\varphi_a(j+k)$. Then:
\textup{(i)} $\varphi_a(j+1)\le\sqrt2\,\varphi_a(j)$;\quad
\textup{(ii)} $A_m^a(j)\le4\sqrt2\,(m+1)^{-1/2}$;\quad
\textup{(iii)} $A_m^a(j)\le8\,\varphi_a(j)$.
Consequently, for $A_m(j):=\frac1{m+1}\sum_{k=0}^mw(j+k)$ one has $w(j+1)\le\sqrt2\,w(j)$, $A_m(j)\le4\sqrt2(m+1)^{-1/2}$ and $A_m(j)\le 8w(j)$.
\end{lemma}
\begin{proof}
(i) $1+|j-a|\le2(1+|j+1-a|)$. (ii) The $m+1$ largest values of $\varphi_a$ on $\Z$ sum to at most
$2\sum_{i=0}^{\lceil m/2\rceil}(1+i)^{-1/2}\le4\sqrt{\lceil m/2\rceil+1}\le4\sqrt{2(m+1)}$.
(iii) Let $d=|j-a|$. If $m\le d/2$, every term has $|j+k-a|\ge d/2$, so $A_m^a(j)\le(1+d/2)^{-1/2}\le\sqrt2\varphi_a(j)$.
If $m>d/2$ then $m+1>(1+d)/2$ and by (ii) $A^a_m(j)\le4\sqrt2\,(m+1)^{-1/2}\le8(1+d)^{-1/2}$.
The statements for $w$ follow by summing with weights $2^{-n}$ ($\sum_n 2^{-n}=1$).
\end{proof}

\begin{theorem}\label{thm:B}
The family $(T_t)_{t\in[0,\infty)}$ is a norm-continuous semigroup of positive (kernel) operators on
$E=\ell^1(\Z,w)\cong\ell^1$, and the following assertions hold.
\begin{enumerate}
\item[(a)] $\sup_{\tau>0}\norm{C_\tau}\le8$ and $\norm{C_\tau f}\le 4\sqrt2\,\tau^{-1/2}\sum_j|f(j)|$ for finitely supported $f$; hence $C_\tau f\to0$ for all $f\in E$, i.e.\ $(T_t)$ is mean ergodic with $P=0$;
\item[(b)] $\norm{T_n\delta_{a_n-n}}\ge\frac12\sqrt{\frac{1+n}{1+\sqrt n}}\ \norm{\delta_{a_n-n}}$ for all $n\in\N$; hence $\sup_t\norm{T_t}=\infty$ and $(T_t)$ is not strongly convergent.
\end{enumerate}
\end{theorem}
\begin{proof}
By Lemma~\ref{lem:A1}, $\norm{S\delta_j}=w(j+1)\le\sqrt2\norm{\delta_j}$, so $S$ is bounded and $(T_t)$ is a norm-continuous positive semigroup.
Let $N_t$ be Poisson with mean $t$. Then $T_t\delta_j=\sum_k\P(N_t=k)\delta_{j+k}$ and $\norm{T_t\delta_j}=\E\,w(j+N_t)$.

(a) Since the norm is additive on the positive cone and $\int_0^\tau\P(N_t=k)\,dt=\P(N_\tau\ge k+1)$,
\[
 \norm{C_\tau\delta_j}=\frac1\tau\sum_{k\ge0}\P(N_\tau\ge k+1)\,w(j+k)=\frac1\tau\,\E\Bigl[\sum_{k=0}^{N_\tau-1}w(j+k)\Bigr]=\frac1\tau\,\E\bigl[H_j(N_\tau)\bigr],
\]
where $H_j(0):=0$ and $H_j(m):=mA_{m-1}(j)$ for $m\ge1$. By Lemma~\ref{lem:A1}, $H_j(m)\le8m\,w(j)$ and
$H_j(m)\le4\sqrt2\sqrt m$ for all $m\ge0$. Hence the expression is $\le\frac1\tau\E[N_\tau]\,8w(j)=8\norm{\delta_j}$, and also
$\le\frac{4\sqrt2}{\tau}\E\sqrt{N_\tau}\le4\sqrt2\,\tau^{-1/2}$. For general $f$, $\norm{C_\tau f}\le\sum_j|f(j)|\norm{C_\tau\delta_j}$.
So $\norm{C_\tau}\le8$ and $C_\tau f\to0$ on the dense set of finitely supported $f$, hence on $E$.

(b) Let $j=a_n-n$ and $t=n$. By Jensen's inequality for the convex function $x\mapsto(1+x)^{-1/2}$ and $\E|N_n-n|\le\sqrt n$,
\[
 \norm{T_n\delta_j}\ge2^{-n}\,\E\,\varphi_{a_n}(a_n-n+N_n)=2^{-n}\E(1+|N_n-n|)^{-1/2}\ge2^{-n}(1+\sqrt n)^{-1/2}.
\]
On the other hand, for $k\ne n$ we have $|a_n-n-a_k|\ge4^n(1+n)$ (for $k<n$: $15\cdot16^{n-1}-n\ge4^n(1+n)$; for $k>n$: $\ge15\cdot16^n$), so
\[
 \norm{\delta_j}=w(a_n-n)\le2^{-n}(1+n)^{-1/2}+\sum_{k\ne n}2^{-k}\bigl(4^n(1+n)\bigr)^{-1/2}\le2\cdot2^{-n}(1+n)^{-1/2}.
\]
Dividing gives (b). A strongly convergent semigroup is bounded, so $(T_t)$ is not strongly convergent.
\end{proof}

\begin{remark}
An analogous continuous model is the right translation $R_tf(x)=f(x-t)$ on $L^1(\R,\tilde w\,dx)$ with
$\tilde w(x)=\sum_{n\ge1}2^{-n}(1+|x-16^n|)^{-1/2}$. Here $\norm{R_tf}=\int|f(x)|\tilde w(x+t)\,dx$, Ces\`aro boundedness
amounts to the one-sided averaging condition $\frac1t\int_0^t\tilde w(x+s)\,ds\le K\tilde w(x)$, and this does not force
$\sup_{x,t}\tilde w(x+t)/\tilde w(x)<\infty$. Theorem~\ref{thm:B} shows that mean ergodicity plus positivity
does \emph{not} imply boundedness, even for bounded generators, so the literal form of Problem~12 fails for $p=1$ as well, and
the boundedness assumption in \cite{GGK} is essential. (Here $\norm{T_t}\le8(t+1)$, since Lemma~\ref{lem:A1} gives $w(j+k)\le8(k+1)w(j)$, and $T_tf/t\to0$.)
\end{remark}

\section{The case \texorpdfstring{$p=\infty$}{p=infinity}}\label{sec:pinfty}
By (L1) below, every $C_0$-semigroup on $L^\infty$ is norm continuous, so this case is degenerate
compared with $1\le p<\infty$. We use the following known results in the proofs of
Proposition~\ref{prop:C} and Theorem~\ref{prop:Cprime}.
\begin{itemize}
\item[(L1)] (\cite[Theorem~3]{Lotz}) Every $C_0$-semigroup on a Grothendieck space with the Dunford--Pettis
property, in particular on $L^\infty(\Omega,\mu)$, is uniformly continuous, i.e.\ has a bounded generator.
\item[(L2)] (\cite[Theorem~5]{Lotz}) Let $E$ be a Grothendieck space with the Dunford--Pettis property (e.g.\
$E=L^\infty(\mu)$) and $T\in\mathcal L(E)$ with $\norm{T^n}/n\to0$. If the Ces\`aro means
$M_n(T)=\frac1n\sum_{k<n}T^k$ have relatively weakly compact orbits, then they converge in operator norm. In particular
this holds if $M_n(T)$ converges strongly.
\item[(Lin)] (Lin \cite{Lin}) If $\norm{T^n}/n\to0$ and $M_n(T)$ converges in operator norm,
then $\operatorname{ran}(I-T)$ is closed.
\item[(PF)] For a positive operator $B$ on a (complexified) Banach lattice, $r(B)\in\sigma(B)$ (see, e.g., \cite[Chapter~V, Proposition~4.1]{Schaefer}).
\end{itemize}

\begin{proposition}\label{prop:C}
Let $(\Omega,\mu)$ be a $\sigma$-finite measure space and let $(T_t)_{t\in[0,\infty)}$ be a positive, bounded and
mean ergodic $C_0$-semigroup on $L^\infty(\Omega,\mu)$. Then $(T_t)$ converges strongly as $t\to\infty$.
\end{proposition}
\begin{proof}
By Lotz' theorem (L1), the generator is bounded, so $(T_t)$ is norm continuous and in particular norm
continuous at infinity. The claim now follows from \cite[Theorem~3.1]{AG} (see also \cite{MM}).
\end{proof}

The boundedness assumption can be omitted, and convergence is exponential in operator norm.

\begin{theorem}\label{prop:Cprime}
Let $(\Omega,\mu)$ be a $\sigma$-finite measure space and let $(T_t)_{t\in[0,\infty)}$ be a positive and mean
ergodic $C_0$-semigroup on $E=L^\infty(\Omega,\mu)$ with mean ergodic projection $P$. Then there are
$M,\varepsilon>0$ such that $\norm{T_t-P}\le Me^{-\varepsilon t}$ for all $t\ge0$. In particular, $(T_t)$ is
bounded and converges in operator norm.
\end{theorem}

Note that neither a kernel assumption nor a boundedness assumption is needed in Theorem~\ref{prop:Cprime}.

\begin{proof}
Identify $E$ with $C(K)$, $K$ compact, as Banach lattices (Kakutani's representation theorem, see e.g.\ \cite[Chapter~II]{Schaefer}); $\mathbf 1$ is an order unit and $\norm S=\norm{S\mathbf 1}_\infty$ for every
positive $S\in\mathcal L(E)$ (as $|Sf|\le S|f|\le\norm f\,S\mathbf 1$). Spectra are taken in the complexification.

By (L1), $T_t=e^{tA}$ with $A\in\mathcal L(E)$. Put $c:=\norm A$.

We show that $A+c\ge0$. If $0\le g\in C(K)$ and $g(x)=0$, then $(Ag)(x)=\lim_{t\downarrow0}t^{-1}(T_tg)(x)\ge0$.
Let $0\le f\in C(K)$, $x\in K$, and write $f=u+v$ with $u:=f\wedge f(x)\mathbf 1$, $v:=(f-f(x)\mathbf 1)^+$. Then $v\ge0$, $v(x)=0$,
so $(Av)(x)\ge0$; and $\norm u_\infty=u(x)=f(x)$, so $(Au)(x)\ge-c\,u(x)$. Hence $((A+c)f)(x)\ge0$.

Next, we show that $\norm{T_t}=o(t)$. By Section~\ref{sec:prelim}, $T_hP=P$ for $h\ge0$, so $AP=0$. Since $A$ is
bounded and $C_\tau f\to Pf$, we get $\tau^{-1}(T_\tau f-f)=AC_\tau f\to APf=0$, i.e.\ $T_\tau f/\tau\to0$ for every
$f\in E$. With $f=\mathbf 1$: $\norm{T_\tau}/\tau=\norm{T_\tau\mathbf 1}_\infty/\tau\to0$.

Now, we show that $\sigma(A)\subseteq D:=\{\lambda:|\lambda+c|\le c\}$. $B:=A+c\ge0$, so $r(B)\in\sigma(B)$ by (PF); hence
$s(A)=r(B)-c\in\sigma(A)$. If $s(A)>0$ then, by the spectral mapping theorem for $e^{tA}$, $\norm{T_t}\ge r(T_t)\ge e^{ts(A)}$,
contradicting Step~3. So $r(B)\le c$ and $\sigma(A)\subseteq D$. Note $D\cap\{\operatorname{Re}\lambda\ge0\}=\{0\}$.

$T:=T_1$ is mean ergodic. Indeed, let $\varphi(z)=(e^z-1)/z$, $\varphi(0)=1$. Its zeros $2\pi ik$, $k\ne0$, lie outside $D$, so
$V:=\varphi(A)=\int_0^1T_r\,dr$ is invertible. Since $\sum_{k<n}T^kV=\int_0^nT_r\,dr$, we get $M_n(T)Vf=C_nf\to Pf$ (with $C_n=C_\tau$ at $\tau=n$), so
$M_n(T)g\to PV^{-1}g=Pg$ for every $g\in E$ (as $PT_r=P$ gives $PV=P$). Also $\norm{T^n}/n=\norm{T_n}/n\to0$ by Step~3.

If $\operatorname{ran}A=\{0\}$, then $A=0$, $T_t=I=P$ and there is nothing to prove. Otherwise, by (L2), $M_n(T)$ converges in norm, and by (Lin) $\operatorname{ran}(I-T)$ is closed. As $I-T=-A\varphi(A)=-\varphi(A)A$
with $\varphi(A)$ invertible, $\operatorname{ran}(I-T)=\operatorname{ran}A$ and $\ker(I-T)=\ker A$. Mean ergodicity of $T$ gives
$E=\ker A\oplus\operatorname{ran}A$ with $F:=\operatorname{ran}A$ closed. $A|_F:F\to F$ is injective ($\ker A\cap F=0$) and onto
(if $y=Ax$ and $x=x_0+x_F$ with $x_0\in\ker A$, $x_F\in F$, then $y=Ax_F$; thus $AF=AE=F$), so $0\in\rho(A|_F)$. Since $E=\ker A\oplus F$ with both summands $A$-invariant, $\sigma(A|_F)\subseteq\sigma(A)\subseteq D$.
Thus $\sigma(A|_F)$ is a compact subset of $D\setminus\{0\}$, whence $s(A|_F)<0$. For a bounded generator the growth bound equals the spectral
bound, so $\norm{T_t|_F}\le Me^{-\varepsilon t}$ for some $\varepsilon>0$. By Section~\ref{sec:prelim}, $P$ maps onto $\ker A$ and vanishes on $F=\operatorname{ran}A$, so $P$ is the projection onto $\ker A$ along $F$, and
$T_t-P=T_t|_F(I-P)$.
\end{proof}

\begin{remark}
Without (L2) the argument above still shows $\sigma(A)\cap i\R\subseteq\{0\}$ and $\norm{T_t}=o(t)$; in the bounded case
Proposition~\ref{prop:C} gives strong convergence without (L2). Positivity enters through
$\norm{T_t}=\norm{T_t\mathbf 1}$ and through the part of the proof of previous theorem; Theorem~\ref{thm:B} shows that positivity and mean ergodicity on $L^1$ do not force boundedness or strong
convergence, even for bounded generators.
\end{remark}


\subsection*{Acknowledgements}
R.~\v{S}krekovski acknowledges partial support from the Slovenian Research and Innovation Agency
program P1-0383. Daniel Velinov acknowledges the partial support by the Ministry of Education and Science, project "Integral Transformations in Applications: New Approaches of Modeling Dynamical Systems".

\subsection*{Declaration on the use of AI}
During the preparation of this work, the authors used Claude (Anthropic, Claude Sonnet 5.5) to improve the structure and wording of the introduction and of some passages. The authors reviewed, verified, and edited the output and take full responsibility for the content of the publication.

\end{document}